\documentclass[pdflatex,sn-mathphys-num]{sn-jnl}% Math and Physical Sciences Numbered Reference Style
\usepackage{graphicx}%
\usepackage{multirow}%
\usepackage{amsmath,amssymb,amsfonts}%
\usepackage{amsthm}%
\usepackage{mathrsfs}%
\usepackage[title]{appendix}%
\usepackage{xcolor}%
\usepackage{textcomp}%
\usepackage{manyfoot}%
\usepackage{booktabs}%
\usepackage{algorithm}%
\usepackage{algorithmicx}%
\usepackage{algpseudocode}%
\usepackage{listings}%

\usepackage{hyperref}

\DeclareMathOperator{\arctanh}{arctanh}

\DeclareMathOperator{\stk}{\mathcal{ST}_k}

\theoremstyle{thmstyleone}%
\newtheorem{theorem}{Theorem}%  meant for continuous numbers
\newtheorem{lemma}{Lemma}
\theoremstyle{thmstyletwo}%
\newtheorem{remark}{Remark}%

\theoremstyle{thmstylethree}%
\renewcommand{\Re}{{\,\operatorname{Re}\,}}
\renewcommand{\Im}{{\,\operatorname{Im}\,}}
\usepackage{caption}
\begin{document}

\title[Pre-Schwarzian norms of $k$-starlike functions]{Pre-Schwarzian norms of $k$-starlike functions}
%\title[Some Properties of $k$-starlike Functions]{Some Properties of $k$-starlike Functions}

\author[1]{\fnm{Chen-ge} \sur{Huang}}\email{chenge\_huang@163.com}
\author[1]{\fnm{Ming} \sur{Li}}\email{mingli@csust.edu.cn}

\author*[2]{\fnm{Xiu-shuang} \sur{Ma}}\email{maxiushuang@hnust.edu.cn}
\equalcont{These authors contributed equally to this work.}

\affil[1]{\orgdiv{School of Mathematics and Statistics}, \orgname{Changsha University of Science and Technology}, \orgaddress{\street{No. 960, 2nd Section, Wanjiali South Road}, \city{Changsha}, \postcode{410114}, \state{Hunan}, \country{China}}}

\affil*[2]{\orgdiv{School of Mathematics and Statistics}, \orgname{Hunan University of Science and Technology}, \orgaddress{\street{Taoyuan Road}, \city{Xiangtan}, \postcode{411201}, \state{Hunan}, \country{China}}}

%\affil*[2]{\orgdiv{Hunan Provincial University Key Laboratory of Multidimensional System Analysis and Intelligent Computing}, \city{Xiangtan}, \postcode{411201}, \state{Hunan}, \country{China}}


\abstract{
%We study the pre-Schwarzian norm of $k$-starlike functions in the unit disk. 
%For $0<k\le1$, we characterize the sharp bound as the maximum of a function of one real variable and prove that the maximizing point is unique. 
%For $0<k<1$, this bound is strictly smaller than the earlier estimate obtained by Kanas.
%%For $k>1$, comparison with a Janowski class yields an explicit upper bound. 
%As an application, we show that the sharp pre-Schwarzian norm bound for sense-preserving harmonic mappings with a $k$-starlike analytic part exceeds the corresponding analytic bound by exactly one.
%We also give a radius within which the analytic part is convex and the harmonic mapping is univalent.
%%%%%%%%%%%%%%%%%%%%%%%%%%%

We determine the sharp upper bound $F(k)$ for the pre-Schwarzian norm of $k$-starlike functions for $k\geq0$.
%Using Schwarz reflection and the theory of Pick functions, 
We also establish a strict concavity property that yields a unique maximizer for $k>0$.
Our approach provides a unified treatment of the extremal problem associated with all three types of conic domains.
%For $0<k<1$, we show that the sharp bound strictly improves a previously known estimate.
As applications, we obtain the sharp pre-Schwarzian norm bound $F(k)+1$ for sense-preserving harmonic mappings with $k$-starlike analytic parts and an explicit lower bound for their radius of univalence.
}



\maketitle

\section{Introduction}

Let $\mathbb{D}=\{z\in\mathbb{C}:|z|<1\}$ denote the open unit disk, and let $\mathcal{A}$ be the class of functions analytic in $\mathbb{D}$ and normalized by $f(0)=0$ and $f'(0)=1$.
%\[
%f(z)=z+\sum_{n=2}^{\infty}a_nz^n.
%\]
We write $\mathcal{S}$ for the subclass of $\mathcal{A}$ consisting of univalent functions. 
For a locally univalent analytic function $f$ in $\mathbb{D}$, the pre-Schwarzian derivative and its norm are defined by
$$
T_f(z)=\frac{f''(z)}{f'(z)}, \quad \|T_f\|=\sup_{z\in\mathbb{D}}(1-|z|^2)|T_f(z)|.
$$
%A central problem in geometric function theory is to determine how geometric restrictions imposed on a function are reflected in analytic quantities associated with its derivatives. 
%Among such quantities, the pre-Schwarzian derivative
%\[
%T_f(z)=\frac{f''(z)}{f'(z)}
%\]
%plays an important role in the theory of locally univalent functions, Bloch spaces, and Teichm\"uller spaces. 
%Its norm is defined by
%\[
%\|T_f\|=\sup_{z\in\mathbb{D}}(1-|z|^2)\left|\frac{f''(z)}{f'(z)}\right|.
%\]
%Thus, estimating $\|T_f\|$ provides quantitative information about the variation of the argument and the distortion of $f'$. 
The pre-Schwarzian norm is closely related to univalence. 
It is well known that $\|T_f\|\leq 6$ for $f\in\mathcal{S}$, while Becker's univalence criterion implies that $\|T_f\|\leq 1$ is sufficient for univalence~\cite{BeckerPommerenke}.
Sharp estimates of the norm have been studied extensively for various subclasses of $\mathcal S$~(see~\cite{yamashita1999,KimSugawa2002,kim2006,Kanas2009,PonnusamySahoo2010,bhowmik2010,kanas2011,sim2015,orouji2018,ali2023pre}). 
%In particular, %Kim--Sugawa \cite{kim2006} introduced a maximal operator method and established sharp norm estimates for close-to-convex type classes. %, also showing that $\|T_f\|<\infty$ if and only if $f$ is uniformly locally univalent. 
%The classical bound $\|T_f\|\leq 6$ for $f\in\mathcal{S}$ and the sufficient condition $\|T_f\|\leq 1$ for univalence illustrate the close relationship between this norm and univalence~\cite{BeckerPommerenke}. 
%Sharp pre-Schwarzian norm estimates are known for several related classes. 
%Yamashita~\cite{yamashita1999} obtained the sharp bounds $6-4\alpha$ and $4(1-\alpha)$ for starlike and convex functions of order $\alpha$, respectively. 
%For further results, see~\cite{ali2023pre,orouji2018,bhowmik2010,sim2015,kanas2011,kim2006,Kanas2009}.
%Related estimates have been obtained for Janowski starlike functions~\cite{ali2023pre}, spirallike functions~\cite{orouji2018}, and concave functions~\cite{bhowmik2010, sim2015}. 
%For Schwarzian norm estimates in Ma--Minda convex classes, see Kanas and Sugawa~\cite{kanas2011}. 
%We shall also use the following result of Sugawa~\cite{sugawa1997} on strongly starlike functions of order $\alpha$,
Recently, Ali et al.~\cite{AliNurezzamanPal2026} obtained sharp pre-Schwarzian norm bounds for two families of Ma--Minda starlike functions. 
For strongly starlike functions of order $\alpha~(0<\alpha<1)$, that is, functions satisfying $|\arg(zf'(z)/f(z))|<\alpha\pi/2$ in $\mathbb{D}$, Sugawa~\cite{sugawa1997} proved the sharp estimate
%Of particular relevance here is the result of Sugawa~\cite{sugawa1997} for strongly starlike functions of order $\alpha$, 
%that is, functions satisfying $|\arg(zf'(z)/f(z))|<\alpha\pi/2$ in $\mathbb{D}$. 
%For $0<\alpha<1$, Sugawa proved the sharp estimate 
\begin{equation}\label{eq:sugawa-bound}
\|T_f\|\leq 2\alpha+M(\alpha),
\end{equation}
where
\begin{equation}\label{eq:sugawa-M}
M(\alpha)=\max_{0<x<1}\frac{1-x^2}{x}\left[\left(\frac{1+x}{1-x}\right)^\alpha-1\right]>2\alpha.
\end{equation}
%In this paper, we study how the additional assumption of $k$-starlikeness affects the bound on $\|T_f\|$.

A related family of starlike functions is obtained by replacing the sector in the definition of strong starlikeness with a conic domain.

%The classical estimate that the pre-Schwarzian norm of every normalized univalent function is at most 6, together with the sufficiency criterion asserting that a locally univalent function is univalent whenever its pre-Schwarzian norm does not exceed 1, already illustrates the close relationship between the pre-Schwarzian norm and univalence; both constants are sharp in their respective settings \cite{BeckerPommerenke}. 

For $k\geq 0$, consider the conic domain %~\cite{kanas1999, kanas2006}
$$
\Omega_k=\{w\in\mathbb{C}:\Re w>k|w-1|\},
$$
and let $p_k$ be the conformal mapping of $\mathbb{D}$ onto $\Omega_k$ normalized by $p_k(0)=1$ and $p_k'(0)>0$.
For explicit representations of $p_k$, see~\cite{kanas1999,KanasWisniowska2000,Kanas2003,kanas2006}.
A function $f\in\mathcal{A}$ is called \textit{$k$-starlike} if
$$
\frac{zf'(z)}{f(z)}\prec p_k(z),
$$
or, equivalently, if $zf'(z)/f(z)\in\Omega_k$ for all $z\in\mathbb{D}$. 
We denote this class by $\stk$. 
When $k=0$, $\Omega_0$ is the right half-plane and $\mathcal{ST}_0=\mathcal{S}^*$, the class of starlike functions, for which the sharp pre-Schwarzian norm bound is $6$~\cite{duren1983}. 
As $k$ increases, the domains $\Omega_k$ become smaller. 
For $k>0$, their boundaries take three distinct forms: the right branch of a hyperbola for $0<k<1$, a parabola for $k=1$, and an ellipse for $k>1$.

%To give an explicit formula for $p_k$, set
%\begin{equation}\label{eq:b}
%b=b(k)=\frac{2}{\pi}\arccos k, \quad 0<k<1.
%\end{equation}
%The map $p_k$ is given by
%\begin{equation}\label{eq:pk}
%p_k(z)=
%\begin{cases}
%\displaystyle \frac{1+z}{1-z},
%    & k=0,\\[6pt]
%\displaystyle 1+\frac{2}{1-k^2}\sinh^2\!\left(b\arctanh\sqrt{z}\right),
%    & 0<k<1,\\[6pt]
%\displaystyle 1+\frac{8}{\pi^2}\left(\arctanh\sqrt{z}\right)^2,
%    & k=1,\\[6pt]
%\displaystyle 1+\frac{2}{k^2-1}
%    \sin^2\!\left(\frac{\pi}{2\mathscr{K}(t)}\mathscr{F}\!\left(\sqrt{\frac{z}t},t\right)\right),
%    & k>1.
%\end{cases}
%\end{equation}
%Here 
%$$
%\mathscr{F}(w,t)=\int_0^w [(1-x^2)(1-t^2x^2)]^{-1/2}\,dx,\quad\mathscr{K}(t)=\mathscr{F}(1,t),
%$$
%and, for $k>1$, the parameter $t\in(0,1)$ is determined by $k=\cosh\left(\frac{\pi\mathscr{K}(\sqrt{1-t^2})}{2\mathscr{K}(t)}\right)$.

%The same function $M$ appears in the known estimate for $\stk$: f
%When $k=0$, $\mathcal{ST}_0=\mathcal{S}^*$ is the classical class of starlike functions, for which the sharp pre-Schwarzian norm bound is $6$.
For $0<k<1$, it was shown in~\cite{Kanas2009} that every $f\in\stk$ satisfies $\|T_f\|\leq U(k)$, where
\begin{equation}\label{eq:Uk}
U(k)=\frac{2b}{\sqrt{1-k^4}}+\frac{M(b)}{1-k^2},
\end{equation}
and $b$ is given by %~\eqref{eq:b}.
\begin{equation}\label{eq:b}
b=b(k)=\frac{2}{\pi}\arccos k, \quad 0<k<1.
\end{equation}
For $k=1$, the estimate in~\cite[Theorem~2.3]{orouji2018}, applied with $\alpha=0$,
yields
\begin{equation}\label{eq:para_bound}
\|T_f\|\leq \frac{8}{\pi}+K,
\end{equation}
where $K\approx 0.947742$ is the sharp pre-Schwarzian norm bound for uniformly convex functions.
For $k>1$, the inclusion $\stk\subseteq\mathcal{S}^*(0,-1/k)$, together with the sharp norm estimate for Janowski starlike functions in~\cite[Theorem~2.1]{ali2023pre}, gives
\begin{equation}\label{eq:ellip_bound}
\|T_f\|\leq \frac{4}{k+\sqrt{k^2-1}}.
\end{equation}

The main purpose of this paper is to determine the sharp pre-Schwarzian norm bound
\begin{equation}\label{eq:sharpbound}
F(k):=\sup_{f\in\mathcal{ST}_k}\|T_f\|
\end{equation}
for all $k\geq0$.

For $f\in\mathcal{ST}_k$, a result of Li and Luo \cite[Theorem~2.3]{LL2026} yields
\begin{equation}\label{eq:upper}
\|T_f\|\leq\sup_{0<s<1}F_k(s),
\end{equation}
provided that $p_k-1$ and $p_k'/p_k$ have nonnegative Maclaurin coefficients, where
\begin{equation}\label{eq:Fks}
F_k(s)=(1-s^2)\left(\frac{p_k'(s)}{p_k(s)}+\frac{p_k(s)-1}{s}\right),\quad 0<s<1.
\end{equation}
We verify both coefficient conditions for $k\geq0$, give a direct proof of~\eqref{eq:upper}, and establish its sharpness in Section~2.

%The main difficulty lies in proving that, for every $k>0$, $F_k$ attains its maximum at a unique point in $(0,1)$.
The main difficulty lies in determining where the supremum in~\eqref{eq:upper} is attained. 
Although the explicit form of $p_k$ varies considerably with $k$, we develop a unified approach based on Schwarz reflection and the theory of Pick functions to establish the strict concavity of $F_k$ for every $k>0$. 
Together with suitable endpoint estimates, this yields the existence and uniqueness of the maximizer in $(0,1)$.

%For every $k\ge0$, applying the result of Li and Luo~\cite[Theorem 2.2]{LL2026} to $p_k$ defined in~\eqref{eq:pk} yields a two-variable formula
%for the sharp pre-Schwarzian norm bound on $\stk$. For $0<s<t<1$, set
%%For $k\geq0$, let
%\begin{equation}\label{eq:Fst}
%F(s,t)=(1-s^2)\sup_{|z|=s}\left|\frac{p_k'(z)}{p_k(z)}\right|+\frac{1-t^2}{t}\sup_{|z|=s}|p_k(z)-1|.
%\end{equation}
%%where $p_k$ is given by~\eqref{eq:pk}. 
%With this notation, the sharp constant is given by
%\begin{equation}\label{eq:Li-Luo2.2}
%F(k):=\sup_{f\in\stk}\|T_f\|=\sup_{0<s<t<1}F(s,t).
%%F_k(s)=(1-s^2)\left(\frac{p_k'(s)}{p_k(s)}+\frac{p_k(s)-1}{s}\right), \quad 0<s<1,
%\end{equation} 
%\begin{equation}\label{eq:sharp-reduction}
%F(k):=\sup_{f\in\stk}\|T_f\|=\sup_{0<s<1}F_k(s).
%\end{equation}
%For $k=0$, we have $F_0(s)=4+2s.$ 
%Hence~\eqref{eq:sharp-reduction} yields $F(0)=\lim_{s\to1^-}F_0(s)=6$, recovering the classical sharp bound for starlike functions~\cite{duren1983}.

As an application of the sharp norm bound, we consider sense-preserving harmonic mappings $f=h+\overline{g}$ in $\mathbb{D}$, and denote by $\mathcal{H}_k^*$ the subclass for which $h\in\stk$ and $g(0)=0$.
Let $J_f=|h'|^2-|g'|^2$ be the Jacobian of $f$ and $\omega=g'/h'$ its dilatation.
Following Hern\'andez and Mart\'in~\cite{hernandez2015}, we write the harmonic pre-Schwarzian derivative and its norm as
\begin{align}
P_f=(\log J_f)_z=\frac{h''}{h'}-\frac{\overline{\omega}\,\omega'}{1-|\omega|^2}, \quad %\nonumber\\
%\label{eq:harmonic-Pf}\\
\|P_f\|=\sup_{z\in\mathbb{D}}(1-|z|^2)|P_f(z)|.\nonumber
%\label{eq:harmonic-norm}
\end{align}
Liu and Ponnusamy~\cite{liu2019} showed that if $\|T_h\|<\infty$, then $\|P_f\|<\infty$ and
\begin{equation}\label{eq:harmonic-norm-comparison}
\bigl|\|P_f\|-\|T_h\|\bigr|\leq 1.
\end{equation}
For related results on the pre-Schwarzian norm of harmonic mappings, see~\cite{graf2016,liu2018,Wang2024,cheng2026}.
%For related results on logharmonic mappings, see~\cite{bravo2022, ali2024log}.
%Sharp pre-Schwarzian norm estimates for harmonic mappings with analytic parts convex of order $\alpha$ were obtained by Wang et al.\cite{Wang2024}.

%The paper is organized as follows. 
%Section~2 collects the auxiliary results needed in the proofs.
%In Section~3, we study this supremum for $k>0$ (Theorem~\ref{thm:maximum}) and compare $F(k)$ with the bound $U(k)$ in~\eqref{eq:Uk} (Theorem~\ref{thm:strict-comparison}) . % and the bound~\eqref{eq:sugawa-bound} obtained from Sugawa's estimate for strongly starlike functions (Theorem~\ref{thm:strict-comparison}).
%%Then we treat the limiting case $k=1$ in Theorem~\ref{thm:parabolic}. 
%%For $k>1$, Theorem~\ref{thm:elliptic-estimate} gives an upper bound by comparison with a Janowski class.
%Section~4 gives two applications to harmonic mappings $f=h+\overline{g}$ in $\mathcal{H}_k^*$: a sharp bound for $\|P_f\|$ (Theorem~\ref{thm:harmonic-norm} ) and a radius on which $h$ is convex and $f$ is univalent (Theorem~\ref{thm:harmonic-radius}).

The paper is organized as follows.
In Section~2, we establish several properties of $p_k$ and prove the strict concavity of the auxiliary function $F_k$ for $k>0$.
In Section~3, we determine the sharp pre-Schwarzian norm bound for $k$-starlike functions and show that it strictly improves the previously known estimate for $0<k<1$.
Finally, we establish a sharp pre-Schwarzian norm bound and give a lower bound for the radius of univalence of $\mathcal{H}_k^*$ in Section~4.

\bigskip

\section{Preliminaries}

Recall that, for each $k\geq 0$, the conditions $p_k(0)=1$ and $p_k'(0)>0$ uniquely determine the conformal mapping $p_k$ of $\mathbb{D}$ onto $\Omega_k$.
%In this section, we derive several properties of $p_k$ for $k\geq 0$ and
%These properties enable us to verify the coefficient conditions used to obtain \eqref{eq:estimate} and to prove the strict concavity of $F_k$ on $(0,1)$ for every $k>0$.
%
We begin with some estimates for functions subordinate to $p_k$.
%The geometry of $\Omega_k$ yields the following estimates for functions subordinate to $p_k$.

\begin{lemma}\label{lem:pk-sector}
Let $k\ge0$ and set 
\begin{equation}\label{eq:alphak}
\alpha_k=1-\frac2{\pi}\arctan k.
\end{equation}
If $q\prec p_k$ in $\mathbb D$, then for every $z\in\mathbb D$,
\begin{equation*}
|\arg q(z)|<\frac{\pi\alpha_k}{2},\quad (1-|z|^2)\left|\frac{q'(z)}{q(z)}\right|\le 2\alpha_k. 
\end{equation*}
%Equality in the logarithmic derivative estimate can occur only when $k=0$. %  
Moreover,
\begin{equation}\label{eq:Req}
\Re q(z)\ge\frac{1}{1+k}\left(k+\frac{1-|z|}{1+|z|}\right). 
\end{equation}
\end{lemma}

\begin{proof}
Each $w\in q(\mathbb D)\subseteq\Omega_k$ satisfies $\Re w>k|w-1|\ge k|\Im w|$. 
For $k>0$, this gives
$$
|\arg w|<\arctan\frac{1}k=\frac{\pi\alpha_k}2; 
$$
for $k=0$, it gives $\Re w>0$. 
Hence $Q=q^{1/\alpha_k}$, with the principal branch, has positive real part. By the Schwarz--Pick lemma,
$$
(1-|z|^2)\left|\frac{q'(z)}{q(z)}\right|\le 2\alpha_k\frac{\Re Q(z)}{|Q(z)|}\le 2\alpha_k.
$$
%If $k>0$, then $\Re q>k/(1+k)>0$, so the image of $Q=q^{1/\alpha_k}$ is bounded away from zero.
%Thus $Q$ is not onto the right half-plane, and the Schwarz--Pick inequality is strict. 
%For $k=0$, equality is attained by $q=p_0$ on the real diameter.

Also, $\Re w>k|w-1|\ge k(1-\Re w)$, so $H=(1+k)q-k$ has positive real part and $H(0)=1$. 
Harnack's inequality gives 
$$
\Re H(z)\ge\frac{1-|z|}{1+|z|},
$$
which proves the last assertion.

\end{proof}

Next we establish several properties of $p_k$ for $k\geq0$. 
These properties allow us to verify the coefficient conditions required for~\eqref{eq:upper} and will also be used to prove the strict concavity of $F_k$ for $k>0$.

Throughout the rest of the paper, we let
$$
\Omega=\mathbb{C}\setminus[1,+\infty) \quad\text{and}\quad \mathbb{H}=\{z\in\mathbb{C}:\Im z>0\}
$$
denote the slit plane and the upper half-plane, respectively.

\begin{lemma}\label{lem:pk}
Let $k\geq 0$. Then the following assertions hold.
\begin{enumerate}
    \item[(i)] Both $p_k-1$ and $p_k'/p_k$ have nonnegative Maclaurin coefficients.

    \item[(ii)] The function $p_k$ admits a single-valued analytic continuation to $\Omega=\mathbb C\setminus[1,+\infty)$. %, which maps the upper half-plane into itself.
    The continuation, also denoted by $p_k$, maps $\mathbb{H}$ into itself.

    \item[(iii)] The function $p_k$ has exactly one zero $-\rho_k$ in $\Omega$, which is simple, and $\rho_0=1$ while $\rho_k>1$ for $k>0$.
\end{enumerate}
\end{lemma}

\begin{proof}
Fix $k\ge0$ and put 
$$
B_k=\frac{p_k-1}{p_k+1}.
$$
Since $p_k(0)=1$ and $\Re p_k>0$ in $\mathbb D$, we have $B_k(0)=0$ and $|B_k|<1$ in $\mathbb D$. 
First we show that $B_k$ extends to a Pick function analytic across $(-\infty,1)$.
%In view of the identities 
%$$
%p_k-1=\frac{2B_k}{1-B_k},\quad \frac{p_k'}{p_k}=\frac{2B_k'}{1-B_k^2},
%$$
%it suffices to show that $B_k$ extends to a Pick function analytic across $(-\infty,1)$.

%Write $\mathbb H=\{z:\Im z>0\}$ for the upper half-plane. 
By symmetry and the normalization $p_k'(0)>0$, the map $p_k$ takes $\mathbb D\cap\mathbb H$ conformally onto $\Omega_k\cap\mathbb H$.

To construct the extension by Schwarz reflection, we transform the upper boundary of $\Omega_k$ into a circular arc.
For $w\in\mathbb H$, define
$$
\Phi_k(w)=\sqrt{k^2+\frac{1+w}{1-w}},
$$
where the principal square root is used. The map $\Phi_k$ takes $\mathbb H$ conformally onto the first quadrant.
Set 
$$
w=1+\rho e^{i\theta},\quad \rho>0,\quad 0<\theta<\pi
$$ 
for $w\in\partial\Omega_k\cap\mathbb H$.
The boundary equation $\Re w=k|w-1|$ gives
$$
\Phi_k(w)=k-e^{-i\theta},
$$
which is the arc of $|\zeta-k|=1$ in the first quadrant. 
Since the image of $\Omega_k\cap\mathbb H$ is connected and $|\Phi_k(w)|\to\infty$ as $w\to1$ within $\Omega_k\cap\mathbb H$, it lies in $|\zeta-k|>1$.

Set 
\begin{equation}\label{eq:psi_k}
\psi_k(z)=\Phi_k\left( p_k(z)\right),\quad z\in\mathbb D\cap\mathbb H. %\psi_k(z)=\Phi_k\circ p_k
\end{equation} 
By the boundary correspondence for Jordan domains, $\psi_k$ extends continuously to the open upper unit semicircle and satisfies $|\psi_k-k|=1$.
Schwarz reflection across the upper unit semicircle then extends $\psi_k$ analytically to $\mathbb H$ by
\begin{equation}\label{eq:reflection}
\psi_k(z)=k+\frac{1}{\overline{\psi_k(1/\bar z)-k}},\quad z\in\mathbb H,\quad |z|>1.
\end{equation}
%Indeed, if $v=u(1/\bar z)$, then the reflected value is $k+(v-k)/|v-k|^2$. 
%Since $|v-k|>1$, this point lies on the segment from $k$ to $v$ and remains in the first quadrant.

%We claim that the extended function $\psi_k$ takes values in the first quadrant.
%Indeed, for $z\in\mathbb H$ with $|z|>1$, put $\zeta=\psi_k(1/\overline z)$.
Since $|\psi_k(1/\overline z)-k|>1$ for $z\in\mathbb H$ with $|z|>1$, the reflection formula gives
$$
\psi_k(z)=\left(1-\frac{1}{|\psi_k(1/\overline z)-k|^2}\right)k+\frac{\psi_k(1/\overline z)}{|\psi_k(1/\overline z)-k|^2},
$$
which lies in the first quadrant.
It follows that
$$
\Im B_k(z)=\frac{2\Re \psi_k(z)\Im \psi_k(z)}{|k^2-\psi_k(z)^2|^2}>0,
$$
and then
$$
B_k(z)=\frac{1}{k^2-\psi_k(z)^2} %,\quad z\in\mathbb D\cap\mathbb H
$$
maps $\mathbb H$ into itself.

It remains to verify the extension across the negative real axis $(-\infty,0)$.
For $-1<x<0$, we have by~\eqref{eq:Req} that
$$
\frac{k}{k+1}<p_k(x)<p_k(0)=1,
$$
so $\psi_k$ has continuous real boundary values $\psi_k(x)>k+1$. 
For $x<-1$, the reflection formula \eqref{eq:reflection} gives
$$
%\lim_{\substack{z\to x\\ z\in\mathbb H}}\psi_k(z)=k+\frac{1}{\psi_k(1/x)-k}\in(k,k+1).
k<\lim_{\substack{z\to x\\ z\in\mathbb H}}\psi_k(z)=k+\frac{1}{\psi_k(1/x)-k}<k+1.
$$
At $x=-1$, $p_k(-1)=k/(1+k)$ gives $\psi_k(-1)=k+1$.
Since $k+1$ is fixed by the circle reflection, the limits from inside and outside the unit disk agree at $-1$.
Then $B_k$ has finite continuous real boundary values on $(-\infty,0)$ and extends analytically across it by Schwarz reflection.
Hence $B_k$ is a Pick function on $\mathbb{H}$ analytic across $(-\infty,1)$ with $B_k(0)=0$. 

%To prove $(i)$, write
%$$
%B_k(z)=\sum_{n=0}^{\infty}c_nz^{n+1}.
%$$   
By Liu and Pego~\cite[Theorem~1]{LiuPego2016}, there exists a finite positive Borel measure $\mu_k$ on $[0,1]$ such that
$$
B_k(z)=\int_{[0,1]}\frac{z}{1-tz}\,d\mu_k(t),\quad z\in\Omega.
$$
Expanding the integrand into a geometric series, we obtain %and integrating term by term
$$
B_k(z)=\sum_{n=0}^{\infty}\left(\int_{[0,1]}t^n\,d\mu_k(t)\right)z^{n+1},\quad z\in\mathbb D.
$$
Hence $B_k$ has nonnegative Maclaurin coefficients.

Differentiation gives %differentiating under the integral sign gives
$$
B_k'(x)=\int_{[0,1]}\frac{d\mu_k(t)}{(1-tx)^2}>0,\quad x\in(-\infty,1).
$$
Moreover,
$$
\mu_k([0,1])=B_k'(0)=\frac{p_k'(0)}2>0.
$$
%the sequence $(c_n)_{n\ge0}$ is completely monotone.
%In particular, $c_n\geq0$ for all $n\geq0$.
%there is a finite positive measure $\mu_k$ on $[0,1]$ such that
%$$
%B_k(z)=\int_{[0,1]}\frac{z}{1-tz}\,d\mu_k(t)=\sum_{n=1}^{\infty}\left(\int_{[0,1]}t^{n-1}\,d\mu_k(t)\right)z^n.
%$$
%In particular, $B_k$ has nonnegative Maclaurin coefficients.
Since $|B_k|<1$ in $\mathbb D$, the identities
$$
p_k-1=2\sum_{j=1}^{\infty}B_k^j,\quad \frac{p_k'}{p_k}=2B_k'\sum_{j=0}^{\infty}B_k^{2j}
$$
show that both functions have nonnegative Maclaurin coefficients. This proves (i).

%To prove $(ii)$, n
Note that %$B_k$, being a nonconstant Pick function analytic across $(-\infty,1)$,
the function $B_k$
%$$
%B_k(z)=\frac{p_k(z)-1}{p_k(z)+1}
%$$ 
is a nonconstant Pick function which is analytic in $\Omega$ and real-valued on $(-\infty,1)$.
%Consequently,
%$$
%\Im B_k(z)\neq 0 \quad \text{whenever} \quad \Im z\neq 0,
%$$
%and
%$$
%B_k'(x)>0,\quad x\in(-\infty,1).
%$$
%In particular, $B_k$ is strictly increasing on $(-\infty,1)$.
%
%Recall that
%\[
%p_k(z)=\frac{1+B_k(z)}{1-B_k(z)}.
%\]
Clearly, $B_k(z)\neq 1$ for any nonreal $z\in\Omega$.
Since $B_k(0)=0$ and $B_k$ is strictly increasing on $(-\infty,1)$, we have $B_k(x)\leq 0$ for $x\leq 0$ and $B_k(x)<1$ for $0<x<1$.
%For $0<x<1$, we have
%$$
%B_k(x)=\frac{p_k(x)-1}{p_k(x)+1}<1.
%$$
Hence, $B_k(z)\neq 1$ for all $z\in\Omega$, and $p_k$ admits a single-valued analytic continuation to $\Omega$.

Therefore,
$$
p_k(z)=\frac{1+B_k(z)}{1-B_k(z)}
$$
defines a single-valued analytic continuation of $p_k$ to $\Omega$. 
Furthermore,
$$
\Im p_k(z)=\frac{2\Im B_k(z)}{|1-B_k(z)|^2}>0,\quad z\in\mathbb H,
$$
which proves (ii).

Finally, we prove (iii). 
Since $p_k(z)=0$ if and only if $B_k(z)=-1$, the Pick property and symmetry imply that any zero of $p_k$ must lie on the negative real axis.

As $x\to-\infty$, we have $p_k(1/x)\to1^-$ and hence $\psi_k(1/x)\to+\infty$.
By~\eqref{eq:reflection},
$$
\psi_k(x)=k+\frac1{\psi_k(1/x)-k}\to k^+.
$$
It follows that
$$
\lim_{x\to-\infty}B_k(x)=\lim_{x\to-\infty}\frac1{k^2-\psi_k^2(x)}=-\infty.
$$
Since $B_k(0)=0$ and $B_k$ is strictly increasing on $(-\infty,1)$, there exists a unique $\rho_k>0$ such that
$$
B_k(-\rho_k)=-1.
$$
%Moreover,
By
$$
B_k(-1)=\frac{p_k(-1)-1}{p_k(-1)+1}=-\frac1{2k+1}, %.
$$
we obtain $\rho_0=1$ and $\rho_k>1$ for $k>0$.
%Finally,
Moreover,
$$
p_k'(-\rho_k)=\frac{2B_k'(-\rho_k)}{(1-B_k(-\rho_k))^2}=\frac12B_k'(-\rho_k)>0.
$$
Hence $-\rho_k$ is the unique zero of $p_k$ in $\Omega$, and the zero is simple.

\end{proof}

The assertion for $p_k$ also follows from Kanas and Sugawa~\cite[Theorem~5.3]{kanas2006}.%, who proved that all
%nonconstant Maclaurin coefficients of $p_k$ are strictly positive for every $k\ge0$.

By Lemma~\ref{lem:pk}(i), both $p_k'/p_k$ and $p_k-1$ have nonnegative Maclaurin coefficients. 
For completeness, we give a direct proof of \eqref{eq:upper} and establish its sharpness.

\begin{lemma}\label{lem:sharp}
Let $k\geq0$. Then
\begin{equation}\label{eq:sharp}
F(k)=\sup_{0<s<1}F_k(s).
\end{equation}
%An extremal function is given by
%\begin{equation}\label{eq:hk}
%h_k(z)=z\exp\left\{\int_0^z\frac{p_k(\zeta)-1}{\zeta}\,d\zeta\right\}.
%\end{equation}
\end{lemma}

\begin{proof}
Let $f\in\stk$. 
By the definition of subordination, there exists an analytic self-map $\omega$ of $\mathbb D$ with $\omega(0)=0$ such that
$$
\frac{zf'(z)}{f(z)}=p_k(\omega(z)).
$$
Logarithmic differentiation gives
$$
T_f(z)=\frac{p_k'(\omega(z))}{p_k(\omega(z))}\omega'(z)+\frac{p_k(\omega(z))-1}{z}.
$$
For $z\in\mathbb D\setminus\{0\}$, put $s=|\omega(z)|$.  %$r=|z|$ and 
By the Schwarz lemma and the Schwarz--Pick lemma, we have
$$
s\leq |z|,\quad |\omega'(z)|\leq\frac{1-s^2}{1-|z|^2}.
$$
Since $p_k-1$ and $p_k'/p_k$ have nonnegative Maclaurin coefficients by Lemma~\ref{lem:pk}(i), we obtain
$$
\begin{aligned}
(1-|z|^2)|T_f(z)|
&\leq (1-s^2)\frac{p_k'(s)}{p_k(s)}+\frac{1-|z|^2}{|z|}(p_k(s)-1)\\
&\leq (1-s^2)\frac{p_k'(s)}{p_k(s)}+\frac{1-s^2}{s}(p_k(s)-1)\\
&=F_k(s).
\end{aligned}
$$
%where the second inequality follows from the monotonicity of $(1-r^2)/r$ on $(0,1)$. 
Here and below, $F_k$ is extended continuously to $s=0$ by setting $F_k(0)=2p_k'(0)$. 
Taking the supremum over $z\in\mathbb D$ yields~\eqref{eq:upper}.

To prove sharpness, consider the function $h_k$ defined by %~\eqref{eq:hk}. 
\begin{equation}\label{eq:hk}
h_k(z)=z\exp\left\{\int_0^z\frac{p_k(\zeta)-1}{\zeta}\,d\zeta\right\}.
\end{equation}
Since
$$
\frac{zh_k'(z)}{h_k(z)}=p_k(z),
$$
we have $h_k\in\stk$ and
\begin{equation}\label{eq:extremal}
(1-s^2)T_{h_k}(s)=F_k(s),\quad 0<s<1.
\end{equation}
Consequently,
$$
\sup_{0<s<1}F_k(s)\leq\|T_{h_k}\|\leq F(k)\leq\sup_{0<s<1}F_k(s).
$$
This proves~\eqref{eq:sharp}.
\end{proof}

For $k=0$, since $\Omega_0$ is the right half-plane, we have $p_0(z)=(1+z)/(1-z)$. 
Substituting $p_0$ into~\eqref{eq:Fks} gives $F_0(s)=4+2s$.
%For $k=0$, we have $F_0(s)=4+2s.$ 
Hence by~\eqref{eq:sharp}, $F(0)=\lim_{s\to1^-}F_0(s)=6$, recovering the classical sharp bound for starlike functions~\cite{duren1983}.

%To determine this supremum, we study the concavity of $F_k$ on $(0,1)$.

%Since $p_k(\mathbb D)$ lies in the right half-plane, $p_k$ has no zeros in $\mathbb D$. 
%For $0<k<1$, we now locate the zeros of the analytic continuation of $p_k$ to $\mathbb C\setminus[1,\infty)$ and establish the strict concavity of $F_k$. 
For $k>0$, we aim to show that the supremum in \eqref{eq:sharp} is attained at a unique point of $(0,1)$.
To establish uniqueness, we prove the strict concavity of $F_k$.

\begin{lemma}\label{lem:concavity}
Let $k>0$. Then
$$
F_k''(s)<0,\quad 0<s<1.
$$
\end{lemma}

\begin{proof}
By Lemma~\ref{lem:pk}(iii), $p_k$ has a unique simple zero $-\rho_k$ in $\Omega$, where $\rho_k>1$.
Thus we may write
$$
p_k(z)=(z+\rho_k)g(z),
$$
where $g$ is analytic and nonvanishing in $\Omega$.
Moreover, $g$ is positive on $(-\infty,1)$ since it is real-valued and $g(0)=1/\rho_k>0$.

Since
$$
\frac{p_k'(z)}{p_k(z)}=\frac{1}{z+\rho_k}+\frac{g'(z)}{g(z)},
$$
the definition of $F_k$ in \eqref{eq:Fks} gives
$$
F_k(s)=\frac{1-s^2}{s+\rho_k}+(1-s^2)\left(\frac{p_k(s)-1}{s}+\frac{g'(s)}{g(s)}\right).
$$
For $z\in\mathbb D$, write
\begin{equation}\label{eq:series}
\frac{p_k(z)-1}{z}=\sum_{n=0}^{\infty}a_nz^n,\quad\frac{g'(z)}{g(z)}=\sum_{n=0}^{\infty}b_nz^n.
\end{equation}
Differentiating twice gives
\begin{equation}\label{eq:2ndD}
\begin{aligned}
F_k''(s)
={}&\frac{2(1-\rho_k^2)}{(s+\rho_k)^3}+\sum_{n=0}^{\infty}(n+1)(n+2)
\left(a_{n+2}-a_n+b_{n+2}-b_n\right)s^n.
\end{aligned}
\end{equation}
Since $\rho_k>1$, it suffices to show that both sequences $(a_n)_{n\geq0}$ and $(b_n)_{n\geq0}$ are nonnegative and nonincreasing.

By Lemma~\ref{lem:pk}(ii), $p_k-1$ is a Pick function analytic across $(-\infty,1)$ and vanishing at the origin.
Then the sequence $(a_n)_{n\geq0}$ is completely monotone by Liu and Pego \cite[Theorem~1]{LiuPego2016}. 
In particular,
$$
a_n\geq a_{n+1}\geq0,\quad n\geq0.
$$

To establish the corresponding property for $(b_n)_{n\geq0}$, we consider the argument of $g$.
Since $p_k$ maps $\mathbb H$ into itself, we have
$$
-\pi<\arg g(z)=\arg p_k(z)-\arg(z+\rho_k)<\pi,\quad z\in\mathbb H.
$$
Hence $\arg g$ is a bounded harmonic function in $\mathbb H$.

Denote by
$$
\theta_k(t)=\lim_{\eta\to0^+}\arg p_k(t+i\eta),\quad t>1
$$
the upper boundary value of $\arg p_k$.
The existence of this limit for every $t>1$ will follow from the reflection formula below.
Since $g$ is positive on $(-\infty,1)$, the boundary values of $\arg g$ are given by
$$
\arg g(t+i0)=\lim_{\eta\to0^+}\arg g(t+i\eta)
=\begin{cases}
0, & t<1,\\
\theta_k(t), & t>1.
\end{cases}
$$
%The existence of this limit for every $t>1$ will also follow from the reflection formula below.
%Since $g$ is positive on $(-\infty,1)$, t
The Poisson integral formula for the upper half-plane gives
$$
\arg g(s+i\eta)=\frac{1}{\pi}\int_1^{+\infty}\frac{\eta\,\theta_k(t)}{(t-s)^2+\eta^2}\,dt,\quad 0<s<1,\quad \eta>0.
$$
Dividing by $\eta$ and letting $\eta\to0^+$, we obtain by the Cauchy--Riemann equations and the dominated convergence theorem,
$$
\begin{aligned}
\frac{g'(s)}{g(s)}=\lim_{\eta\to0^+}\frac{\arg g(s+i\eta)}{\eta}=\frac{1}{\pi}\int_1^\infty\frac{\theta_k(t)}{(t-s)^2}\,dt,
\end{aligned}
$$
where we have used $0\leq\theta_k(t)\leq\pi$.

Expanding the kernel into a power series and integrating term by term, we obtain
$$
\frac{g'(s)}{g(s)}=\sum_{n=0}^{\infty}\left(\frac{n+1}{\pi}\int_1^\infty\frac{\theta_k(t)}{t^{n+2}}\,dt\right)s^n.
$$
Comparing coefficients with \eqref{eq:series} and making the substitution $u=t^{-(n+1)}$, we have
%$$
\begin{align}
b_n  
&=\frac{n+1}{\pi}\int_1^\infty\frac{\theta_k(t)}{t^{n+2}}\,dt \label{eq:bnt} \\ 
&=\frac{1}{\pi}\int_0^1\theta_k\left(u^{-1/(n+1)}\right)\,du\geq0. \notag
\end{align}
%$$
Since $u^{-1/(n+1)}$ decreases with $n$ for each $u\in(0,1)$, it suffices to show that $\theta_k(t)$ is nondecreasing on $(1,+\infty)$.

Recall that the function $\psi_k$ given by \eqref{eq:psi_k} satisfies
$$
\psi_k(z)^2=k^2-1-\frac{2}{p_k(z)-1}.
$$
For $t>1$, the function
$$
\psi_k\left(\frac1t+i0\right)^2=k^2-1-\frac{2}{p_k(1/t)-1}
$$
is real-valued and strictly decreasing on $(1,+\infty)$, since $p_k(0)=1$ and $p_k'(s)>0$ for $0<s<1$ by Lemma~\ref{lem:pk}(i).

To determine $\theta_k(t)$, we first compute the upper boundary values of $p_k$ on $(1,+\infty)$.
Substituting the reflected value from \eqref{eq:reflection} yields
%It follows by \eqref{eq:reflection} that
\begin{align}
%\begin{equation*}
%\begin{aligned}
p_k(t+i0)
&=1+\frac{2}{k^2-1-\psi_k(t+i0)^2} \notag\\
&=1+(p_k(1/t)-1)\left(k-\overline{\psi_k(1/t+i0)}\right)^2. \label{eq:pk_bound}
%\end{aligned}
%\end{equation*}
\end{align}
Since $\psi_k(1/t+i0)^2$ is real, $\psi_k(1/t+i0)$ lies either on the nonnegative real axis or on the positive imaginary axis.

If $\psi_k(1/t+i0)$ is real, then $p_k(t+i0)>0$ since $p_k(1/t)>1$. Hence $\theta_k(t)=0$.
Moreover, since $\psi_k(1/t+i0)^2$ is strictly decreasing in $t$, this case, if it occurs, corresponds to an initial interval of $(1,+\infty)$.

Otherwise, write $\psi_k(1/t+i0)=iy$, where
\begin{equation}\label{eq:yt}
y=y(t)=\sqrt{1-k^2+\frac{2}{p_k(1/t)-1}}>0.
\end{equation}
%Then $y$ is strictly increasing in $t$ and satisfies $y^2>1-k^2$. 
We obtain by \eqref{eq:pk_bound}
$$
p_k(t+i0)=\frac{3k^2-1-y^2+4kyi}{k^2+y^2-1}.
$$
Thus $0<\theta_k(t)<\pi$ and
$$
\cot\theta_k(t)=\frac{3k^2-1-y^2}{4ky}.
$$
Since \eqref{eq:yt} implies that $y^2>1-k^2$ and $y'(t)>0$, we have
$$
\frac{d}{dt}\cot\theta_k(t)=-\frac{y^2+3k^2-1}{4ky^2}y'(t)<0.
$$
%$$
%\frac{d}{dy}\left(\frac{3k^2-1-y^2}{4ky}\right)=-\frac{y^2+3k^2-1}{4ky^2}<0.
%$$
It follows that $\theta_k(t)$ is strictly increasing in this case.

Combining the two cases, we conclude that $\theta_k(t)$ is nondecreasing on $(1,+\infty)$ and satisfies 
\begin{equation}\label{eq:theta_k}
0\leq\theta_k(t)<\pi.
\end{equation}

From \eqref{eq:bnt}, we have
$$
b_n\geq b_{n+1}\geq0,\quad n\geq0.
$$
Substituting these estimates into \eqref{eq:2ndD}, we obtain
$$
F_k''(s)\leq\frac{2(1-\rho_k^2)}{(s+\rho_k)^3}<0,\quad 0<s<1.
$$
This completes the proof.

\end{proof}

\bigskip

\section{Pre-Schwarzian norm estimates for $k$-starlike functions}

%In this section, we determine the sharp upper bound for the pre-Schwarzian norm of $k$-starlike functions for $k>0$. %when $0<k\le 1$ and obtain an explicit upper bound when $k>1$.

In this section, we characterize the sharp pre-Schwarzian norm bound for $k$-starlike functions and compare it with a previously known upper bound.

\begin{theorem}\label{thm:maximum}
Let $k>0$. Then $F_k$ attains its maximum at the unique solution $s_0=s_0(k)$ of $F_k'(s)=0$ in $(0,1)$.
The sharp norm bound is
$$
F(k)=\sup_{f\in\mathcal{ST}_k}\|T_f\|=F_k(s_0).
$$
\end{theorem}

\begin{proof}
Expanding $F_k$ at the origin gives
$$
F_k(s)=2p_k'(0)+\left(\frac32p_k''(0)-p_k'(0)^2\right)s+O(s^2).
$$
It follows from Lemma~\ref{lem:pk}(i) that the Maclaurin coefficients of $p_k'/p_k$ are nonnegative. 
In particular,
$$
\left(\frac{p_k'}{p_k}\right)'(0)=p_k''(0)-p_k'(0)^2\geq0.
$$
Then we obtain
$$
F_k'(0^+)=\frac32p_k''(0)-p_k'(0)^2\geq\frac12p_k'(0)^2>0.
$$

Next, we consider the behavior of $F_k$ as $s\to1^-$.
Recall from the proof of Lemma~\ref{lem:concavity} that
$$
\frac{p_k'(s)}{p_k(s)}=\frac{1}{s+\rho_k}+\sum_{n=0}^{\infty}b_ns^n,
$$
where $b_n\geq b_{n+1}\geq0$. 
Moreover, we have by \eqref{eq:bnt} and \eqref{eq:theta_k} that
$$
b_0=p_k'(0)-\frac{1}{\rho_k}=\frac{1}{\pi}\int_1^\infty\frac{\theta_k(t)}{t^2}\,dt<1.
$$
It follows that
$$
\frac{p_k'(s)}{p_k(s)}\leq\frac{1}{s+\rho_k}+\frac{b_0}{1-s}.
$$
Integrating from $0$ to $s$ and using $p_k(0)=1$, we obtain
$$
p_k(s)\leq\left(1+\frac{s}{\rho_k}\right)(1-s)^{-b_0}.
$$
Since $b_0<1$, this yields
$$
\lim_{s\to1^-}\frac{1-s^2}{s}(p_k(s)-1)=0.
$$

On the other hand, since $(b_n)_{n\geq0}$ is nonnegative and nonincreasing, we have 
$$
(1-s^2)\sum_{n=0}^{\infty}b_ns^n=b_0+b_1s-\sum_{n=2}^{\infty}(b_{n-2}-b_n)s^n, %\le2b_0.
$$
where the series on the right converges uniformly on $[0,1]$.
Then
$$
\lim_{s\to1^-}(1-s^2)\sum_{n=0}^{\infty}b_ns^n=2\lim_{n\to\infty}b_n.
$$
Combining the above limits, we obtain
$$
F_k(1^-)=2\lim_{n\to\infty}b_n\leq 2b_0=2p_k'(0)-\frac{2}{\rho_k}<2p_k'(0)=F_k(0^+).
$$

Since $F_k'(0^+)>0$ and $F_k(1^-)<F_k(0^+)$, neither endpoint maximizes the continuous extension of $F_k$ to $[0,1]$. 
Hence $F_k$ attains its maximum at some $s_0\in(0,1)$, where $F_k'(s_0)=0$.

By Lemma~\ref{lem:concavity}, $F_k''(s)<0$ for $0<s<1$. 
Thus $F_k'$ is strictly decreasing, and $s_0$ is its unique zero.

It now follows from Lemma~\ref{lem:sharp} that
$$
F(k)=\sup_{0<s<1}F_k(s)=F_k(s_0).
$$
%The sharp norm bound now follows from the preceding norm estimate and its sharpness.

\end{proof}

In the following theorem, we compare the sharp norm bound $F(k)$ with the earlier estimate $U(k)$ for $0<k<1$. %given by \eqref{eq:Uk} 
For this purpose, we recall the explicit formula for $p_k$ in this case~\cite{kanas2006},
$$
p_k(s)=1+\frac{2}{1-k^2}\sinh^2\left(b\arctanh\sqrt{s}\right),\quad 0<s<1,
$$
where $b$ is defined in~\eqref{eq:b}.
%In the following theorem, we compare the sharp norm bound $F(k)$ in Theorem~\ref{thm:maximum} with the earlier bound $U(k)$ given by \eqref{eq:Uk} for every $k\in(0,1)$. %and the bound in \eqref{eq:sugawa-bound} obtained from Sugawa for every $k\in(0,1)$.%$2\alpha_k+M(\alpha_k)$ 

\begin{theorem}\label{thm:strict-comparison}
Let  $0<k<1$. For every $f\in\stk$, we have
$$
\|T_f\|\le F(k)< U(k), 
$$
where $U(k)$ is given by~\eqref{eq:Uk}.
$$
%S(k)=2\alpha_k+M(\alpha_k),\quad 
%U(k)=\frac{2b}{\sqrt{1-k^4}}+\frac{M(b)}{1-k^2}.%,
$$
%and $\alpha_k$ is defined by \eqref{eq:alphak}.
\end{theorem}

\begin{proof}

Applying Lemma~\ref{lem:pk-sector} to $q=p_k$, we obtain
$$
F_k(s)=(1-s^2)\frac{p_k'(s)}{p_k(s)}+\frac{1-s^2}s\left(p_k(s)-1\right)\le 2\alpha_k+\frac{1-s^2}{s}\bigl(p_k(s)-1\bigr),\quad 0<s<1,
$$
where $\alpha_k$ is given by \eqref{eq:alphak}.
Since $2b<2b/\sqrt{1-k^4}$, it suffices to prove that
\begin{equation}\label{eq:comparison-reduction}
2(\alpha_k-b)+\frac{1-s^2}{s}\bigl(p_k(s)-1\bigr)\le \frac{M(b)}{1-k^2}.
\end{equation}

We first estimate the term involving $p_k$. 
%%%%%%
Let 
$$
P_b(s)=(\frac{1+s}{1-s})^b~\operatorname{and}~\xi=\frac{2\sqrt{s}}{1+s}. 
$$
Using $1\pm \xi=(1\pm\sqrt{s})^2/(1+s)$, direct differentiation gives
$$
\frac{(1-k^2)p_k'(s)}{P_b'(s)}=\frac{(1+\xi)^b-(1-\xi)^b}{2\xi}\le \frac{1+b}{2},
$$
since $(1+\xi)^b\le 1+b\xi$ and $(1-\xi)^b\ge 1-\xi$ for $0<b<1$.

Integrating from $0$ to $s$ and using $p_k(0)=P_b(0)=1$, we obtain
$$
(1-k^2)\bigl(p_k(s)-1\bigr)\le \frac{1+b}{2}\bigl(P_b(s)-1\bigr).
$$
Multiplying by $(1-s^2)/s$ and applying~\eqref{eq:sugawa-M} gives
\begin{equation}\label{eq:pk-one}
(1-k^2)\frac{1-s^2}{s}\bigl(p_k(s)-1\bigr)\le \frac{1+b}{2}M(b).
\end{equation}

It remains to estimate $2(\alpha_k-b)$. Write $r=\sqrt{1-k^2}$.
Since %$\arctan$ is concave on $[0,\infty)$ and vanishes at zero,
$$
\arctan k\ge r\arctan\frac{k}{r}=r\arcsin k
$$
%As 
and
$$
1-b=\frac2\pi\arcsin k~\operatorname{and}~1-\alpha_k=\frac2\pi\arctan k,
$$
it follows that 
$$
\alpha_k-b\le (1-r)(1-b).
$$
Hence
\begin{equation}\label{eq:alphak-b}
2(1-k^2)(\alpha_k-b)\le 2r^2(1-r)(1-b)\le \frac{r}{2}(1-b)< b(1-b),
\end{equation}
where we used $r(1-r)\le 1/4$ and $r=\sin(\pi b/2)<2b$.

Combining the two estimates \eqref{eq:pk-one} and \eqref{eq:alphak-b} and using $M(b)>2b$ from~\eqref{eq:sugawa-M}, we obtain
$$
\begin{aligned}
(1-k^2)\left[2(\alpha_k-b)+\frac{1-s^2}{s}\bigl(p_k(s)-1\bigr)\right]
&< b(1-b)+\frac{1+b}{2}M(b) \\
&< \frac{1-b}{2}M(b)+\frac{1+b}{2}M(b)= M(b).
\end{aligned}
$$
This proves~\eqref{eq:comparison-reduction}. 
Taking the supremum over $0<s<1$ and using~\eqref{eq:sharp}, we conclude that
$$
F(k)\le 2b+\frac{M(b)}{1-k^2}<\frac{2b}{\sqrt{1-k^4}}+\frac{M(b)}{1-k^2}=U(k).
$$

\end{proof}

\begin{figure}[H]%[htbp]
  \centering
  \includegraphics[width=\linewidth]{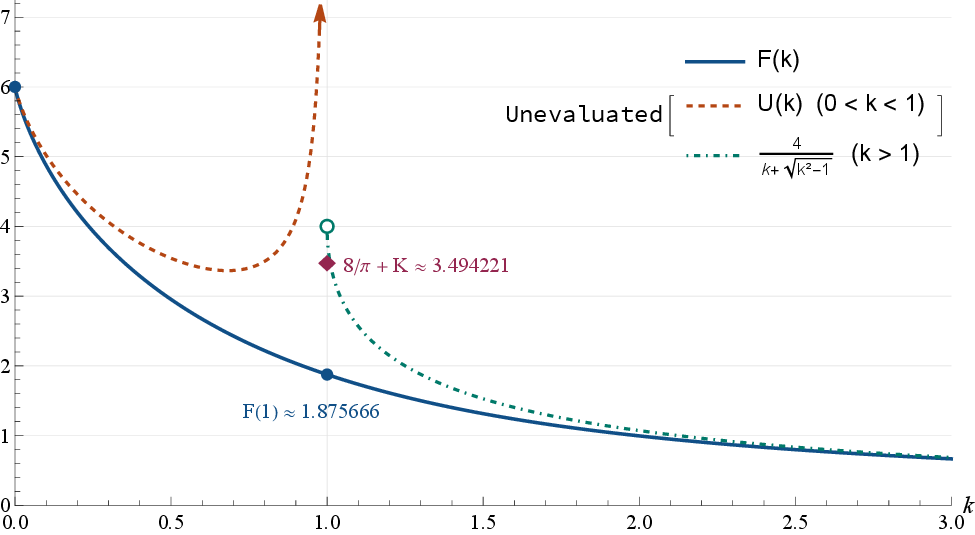}
  \caption{Numerical comparison of $F(k)$ (solid curve) with $U(k)$ for $0<k<1$, $8/\pi+K$ at $k=1$ (diamond), and $4/(k+\sqrt{k^2-1})$ for $1<k\leq3$.
  The open circle marks the limit $4$ of the Janowski bound as $k\to1^+$.}
  \label{fig:Fk-unified}
\end{figure}

\begin{remark}
Every $k$-starlike function is strongly starlike of order $\alpha_k$. % for $k>0$.
Sugawa's estimate~\eqref{eq:sugawa-bound} gives
$$
F(k)\le S(k):=2\alpha_k+M(\alpha_k), \quad k>0.
$$

In the parabolic case $k=1$, solving the equation $F_1'(s)=0$ numerically gives
$$
  s_1\approx0.471996,\quad F(1)=F_1(s_1)\approx1.875666,
$$
whereas the upper bound in \eqref{eq:para_bound} is $8/\pi+K\approx3.494221$.
%For comparison, $S(1)\approx2.107813$ and $8/\pi+K\approx3.494221~\eqref{eq:para_bound}$.

In the elliptic case $k>1$, taking $k=2$ gives $F(2)\approx0.995716$, compared with the Janowski bound $4/(2+\sqrt{3})\approx1.071797$ by~\eqref{eq:ellip_bound}.
Figure~\ref{fig:Fk-unified} compares the sharp bound $F(k)$ with $U(k)$ for $0<k<1$, $8/\pi+K$ for $k=1$, and the Janowski bound for $k>1$.
\end{remark}

%At each value of $k$ sampled in Figure~\ref{fig:k_starlike_bounds}, the numerical values satisfy $F(k)<S(k)<U(k)$.
%Figure~\ref{fig:k_starlike_bounds} provides a numerical comparison of the sharp bound $F(k)$ and the upper bounds $S(k)$ and $U(k)$ for $0<k<1$.
%%The dot at $k=1$ shows the value of $F(1)$ computed numerically from~\eqref{eq:sharp-reduction} using $p_1$ in \eqref{eq:pk}. 
%\end{remark}
%%See Figure~\ref{fig:k_starlike_bounds} for the comparison of $F(k)$ and $U(k)$.
%\begin{figure}[htbp]
%\centering
%\includegraphics[width=0.90\textwidth]{Fk_Kanas_Sugawa.pdf}
%\caption{Comparison of the pre-Schwarzian norm bound. }
%\label{fig:k_starlike_bounds}
%\end{figure}

\bigskip

\section{Harmonic mappings with a $k$-starlike analytic part}

This section concerns a pre-Schwarzian norm estimate and the radius of univalence for the class $\mathcal{H}_k^*.$ 
We first establish a sharp pre-Schwarzian norm bound in terms of the corresponding analytic bound $F(k)$ defined in \eqref{eq:sharpbound} and characterized in Lemma~\ref{lem:sharp}.

\begin{theorem}%[Sharp pre-Schwarzian norm bound]
\label{thm:harmonic-norm}
Let $k\ge0$ and $f=h+\overline{g}\in\mathcal{H}_k^*$. Then %the sharp estimate
$$
\|P_f\|\le F(k)+1%.
$$
and the bound is sharp.
\end{theorem}

\begin{proof}
By~\eqref{eq:sharpbound} and~\eqref{eq:harmonic-norm-comparison}, every $f=h+\overline{g}\in\mathcal{H}_k^*$ satisfies
$$
\|P_f\|\leq \|T_h\|+1\leq F(k)+1.
$$
It remains to prove that this bound is sharp for $\mathcal{H}_k^*$.
%%%%%%%%%%%

%Fix $k\ge0$ and c
Let $h_k$ be the extremal function~\eqref{eq:hk}.
%Choose $h_k\in\mathcal A$ so that $zh_k'(z)/h_k(z)=p_k(z)$. 
%Then $h_k\in\stk$, and by~\eqref{eq:Fks} we have
%$$
%(1-s^2)T_{h_k}(s)=F_k(s), \quad 0<s<1.
%$$
%For $0<s<t<1$, set
%Fix $s\in(0,1)$. For $s<t<1$, set
For $s\in(0,1)$, set
$$
\omega_t(z)=\frac{z-t}{1-tz},\quad s<t<1,
$$
and let $g_{k,t}$ be the analytic function determined by
$$
g_{k,t}'=\omega_t h_k',\quad g_{k,t}(0)=0.
%g_{k,t}(z)=\int_0^z \omega_t(\zeta)h_k'(\zeta)\,d\zeta.
$$
Then $f_{k,t}=h_k+\overline{g_{k,t}}\in\mathcal H_k^*$. 
Since 
$$
T_{h_k}(s)>0,\quad \omega_t(s)=\frac{s-t}{1-ts}<0,
$$
and
$$
\omega_t'(s)=\frac{1-|\omega_t(s)|^2}{1-s^2},
$$
it follows from~\eqref{eq:extremal} that
%we obtain
$$
\begin{aligned}
(1-s^2)|P_{f_{k,t}}(s)|
&=(1-s^2)\left|T_{h_k}(s)-\frac{\overline{\omega_t(s)}\,\omega_t'(s)}{1-|\omega_t(s)|^2}\right|\\
&=(1-s^2)T_{h_k}(s)-\omega_t(s)\\
&=F_k(s)+\frac{t-s}{1-ts}.
\end{aligned}
$$
Letting $t\to1^-$ for each $s\in(0,1)$ and then taking the supremum over $s$, we obtain %by~\eqref{eq:sharp-reduction} 
$$
\sup_{f\in\mathcal H_k^*}\|P_f\|\ge\sup_{0<s<1} \left(F_k(s)+1\right)=F(k)+1.
$$
Together with the upper bound, this proves sharpness.

\end{proof}

The sharp pre-Schwarzian norm bound for the analytic part also yields a lower bound for the radius of univalence of functions in $\mathcal{H}_k^*$.
Indeed, since $\|T_h\|\leq F(k)$, we have
$$
\Re\left(1+zT_h(z)\right)\geq 1-\frac{|z|F(k)}{1-|z|^2}>0
$$
for
$$
|z|<r(k):=\frac{\sqrt{F(k)^2+4}-F(k)}{2}.
$$
Thus $h$ is convex in $\mathbb{D}_{r(k)}$ and  $f$ is univalent there.

An explicit lower bound can be obtained by estimating $\Re(1+zT_h(z))$ directly from the subordination $zh'/h\prec p_k$.
%In the following theorem we give a lower bound for the radius of univalence of $\mathcal H_k^*$.
%We conclude with a lower bound for the radius of univalence of $\mathcal H_k^*$. 
%Write $\mathbb D_r=\{z\in\mathbb C:|z|<r\}$.

\begin{theorem}%[Radii of convexity and univalence]
\label{thm:harmonic-radius}
Let $k\ge0$ and $f=h+\overline{g}\in\mathcal{H}_k^*$. 
Then $h$ is convex and $f$ is univalent in $\mathbb{D}_{R(k)}$, where
$$
R(k)=\frac{1+k}{1+(1+k)\alpha_k+\sqrt{k^2+(1+k)^2\alpha_k^2+2(1+k)\alpha_k}},
$$
and $\alpha_k$ is given by \eqref{eq:alphak}.
\end{theorem}

\begin{proof}
Put
$$
p(z)=\frac{zh'(z)}{h(z)},\quad p(0)=1.%=zT_h(z)
$$
Since $h\in\stk$, we have $p\prec p_k$. By Lemma~\ref{lem:pk-sector}, for $|z|=r$,
$$
\Re p(z)\ge 1-\frac{2r}{(1+k)(1+r)},
$$
and
$$
\left|\frac{p'(z)}{p(z)}\right|\le \frac{2\alpha_k}{1-r^2}.
$$
Using the identity
$$
1+\frac{zh''(z)}{h'(z)}=p(z)+\frac{zp'(z)}{p(z)},
$$
we obtain
$$
\Re\left(1+\frac{zh''(z)}{h'(z)}\right)\ge 1-\frac{2r}{(1+k)(1+r)}-\frac{2\alpha_k r}{1-r^2}=:L_k(r).
$$
For each $k\ge0$, $L_k(r)$ decreases strictly from $1$ to $-\infty$ as $r$ increases from $0$ to $1$. 
Clearing denominators in $L_k(r)=0$ gives
$$
(1-k)r^2-2\bigl[1+(1+k)\alpha_k\bigr]r+(1+k)=0.
$$
Its unique root in $(0,1)$ is the value $R(k)$ stated above.
Thus $L_k(r)>0$ for $0\le r<R(k)$, and the analytic convexity criterion shows that $h$ is convex in $\mathbb D_{R(k)}$. % onto a convex domain $\Omega$.
Since $f$ is sense-preserving, its univalence follows from Clunie and Sheil-Small~\cite[Theorem~5.17]{CS1984}.
%Since $h$ is convex in $\mathbb D_{R(k)}$ and $f$ is sense-preserving, the theorem of Clunie and Sheil-Small \cite[Theorem~5.17]{CS1984} implies that $f$ is univalent in $\mathbb D_{R(k)}$.

%We next prove the univalence of $f$. It suffices to show that 
%\begin{equation*}
%%\label{eq:univ}
%\left|g(z_2)-g(z_1)\right|<\left|h(z_2)-h(z_1)\right|
%\end{equation*}
%for distinct $z_1,z_2\in\mathbb{D}_{R(k)}.$ 
%%Let $\Omega=h\left(\mathbb D_{R(k)}\right)$ and
%%$$
%%w=h(z), \quad \Theta(w)=g\circ h^{-1}(w).
%%$$
%Set
%$$
%\Theta(w)=g\circ h^{-1}(w), \quad w\in\Omega.
%$$
%Then $\Theta$ is analytic in $\Omega$ and
%$$
%\Theta'(w)=\frac{g'(h^{-1}(w))}{h'(h^{-1}(w))}, \quad |\Theta'(w)|<1.
%$$
%Let $w_j=h(z_j),~j=1,2$. %, the segment $[w_1,w_2]$ lies in $\Omega$. 
%The segment $[w_1,w_2]$ is a compact subset of $\Omega$, so integration along this segment gives
%$$
%\begin{aligned}
%|g(z_2)-g(z_1)|
%&=|\Theta(w_2)-\Theta(w_1)| \\
%&\le |w_2-w_1|\max_{w\in[w_1,w_2]}|\Theta'(w)| \\
%&< |w_2-w_1|\\
%&=|h(z_2)-h(z_1)|.
%\end{aligned}
%$$
%Hence $f(z_2)\ne f(z_1)$ as required.

\end{proof}

\begin{remark}
For $k=0$, Theorem~\ref{thm:harmonic-radius} gives
$$
R(0)=2-\sqrt{3}>\sqrt{10}-3=r(0),
$$
where $2-\sqrt{3}$ is the classical sharp radius of convexity for analytic starlike functions.
Moreover, both $r(k)$ and $R(k)$ tend to $1$ as $k\to\infty$.
\end{remark}

\bigskip

%%%%%%%%%%%%%%%%% Declaration of generative AI %%%%%%%%%%%%%%%%%%

\section*{Declaration of generative AI and AI-assisted technologies in the manuscript preparation process}

The authors used ChatGPT (OpenAI) to improve the language and presentation of the manuscript, explore mathematical arguments, and assist with the literature review.
The authors independently verified the mathematical results and references, revised the manuscript, and take full responsibility for its content.

\bigskip
%%%%%%%%%%%%%%%%% REFERENCES %%%%%%%%%%%%%%%%%%

%\bibliographystyle{elsarticle-num-names}
%\bibliographystyle{plain} %plain unsrt
\makeatletter
\immediate\write\@auxout{\string\citation{snSort}}
\makeatother
\bibliography{refs}

\section*{Statements and Declarations:}
	\vskip.05in
	\noindent{\bf Funding: }
	The present investigation was supported by the \textit{Natural Science Foundation of Hunan Province} under Grant no. 2026JJ60325.
	\vskip.05in
	\noindent{\bf Financial interests:} 
 The authors declare they have no financial interests.
 	\vskip.05in
	\noindent{\bf Author contributions:} All authors contributed to the study conception and design. Material preparation, data collection and analysis were performed by Chen-ge Huang, Ming Li and Xiu-shuang Ma. The first draft of the manuscript was written by Ming Li and all authors commented on previous versions of the manuscript. All authors read and approved the final manuscript.

%\noindent
%\textbf{Open Access}
%This article is licensed under a Creative Commons Attribution 4.0 International License, which permits use, sharing, adaptation, distribution and reproduction in any medium or format, as long as you give appropriate credit to the original author(s) and the source, provide a link to the Creative Commons licence, and indicate if changes were made. The images or other third party material in this article are included in the article's Creative Commons licence, unless indicated otherwise in a credit line to the material. If material is not included in the article's Creative Commons licence and your intended use is not permitted by statutory regulation or exceeds the permitted use, you will need to obtain permission directly from the copyright holder. To view a copy of this licence, visit \url{http://creativecommons.org/licenses/by/4.0/}.



\end{document}